\documentclass[12pt,leqno]{amsart}
\usepackage{enumerate}
\usepackage{amsrefs}
\usepackage{amsfonts,amsmath,amssymb,amscd,amsthm,bm,cancel}
\usepackage{url}
\usepackage{graphicx}
\usepackage[linktocpage=true,colorlinks,citecolor=magenta,
            linkcolor=blue,urlcolor=magenta]{hyperref}
\usepackage{multicol}
\usepackage{comment}
\usepackage[margin=1in]{geometry}

\usepackage{tikz}
\usepackage{tikz-3dplot}
\usetikzlibrary{arrows.meta}

\makeatletter
\@namedef{subjclassname@2020}{\textup{2020} Mathematics Subject Classification}
\makeatother
\newtheorem{thm}{Theorem}[section]
\newtheorem{lem}[thm]{Lemma}
\newtheorem{prop}[thm]{Proposition}
\newtheorem{cor}[thm]{Corollary}
\theoremstyle{remark}
\newtheorem{rem}[thm]{Remark}
\newtheorem*{ack}{Acknowledgments}

\numberwithin{equation}{section}
\allowdisplaybreaks

\newcommand{\R}{\mathbb{R}}
\newcommand{\Sph}{\mathbb{S}^{n}}
\newcommand{\avg}[1]{\left\langle #1\right\rangle}
\newcommand{\ip}[2]{\left\langle #1,#2\right\rangle}

\begin{document}

\title[Non-spherical shrinkers of the $\alpha$-Gauss curvature flow]
{Non-spherical self-similar solutions of the $\alpha$-Gauss curvature flow via bifurcation theory}

\author{Shanze Gao}
\address{School of Mathematics, Guangxi University, Nanning 530004, P. R. China}
\address{Guangxi Center for Mathematical Research, Guangxi University, Nanning 530004, P. R. China}
\email{\href{mailto:gaoshanze@gxu.edu.cn}{gaoshanze@gxu.edu.cn}}

\author{Yao Wan}
\address{Department of Mathematics, The Chinese University of Hong Kong, Shatin, Hong Kong}
\email{\href{mailto:yaowan@cuhk.edu.hk}{yaowan@cuhk.edu.hk}}


\begin{abstract}
We construct closed, strictly convex, axisymmetric self-similar solutions of the $\alpha$-Gauss curvature flow in $\mathbb{R}^{n+1}$ by using local bifurcation theory. 
For every spherical harmonic degree $\ell\geq3$, a real-analytic branch of non-ellipsoidal shrinkers bifurcates from the sphere at $\alpha_\ell=1/[(\ell-1)(n+\ell)]$.
At the first non-affine exponent $\alpha_*=1/[2(n+3)]$, we compute the quadratic variation of $\alpha$ along the degree-three branch. The branch lies on the side $\alpha<\alpha_*$ for $1\leq n\leq 10$, and on the side $\alpha>\alpha_*$ for $n\geq 11$.
As a result, there exists $\delta_n>0$ for $n\geq 11$ such that every $\alpha\in(\alpha_*,\alpha_*+\delta_n)$ admits a non-spherical axisymmetric shrinker.
\end{abstract}

\maketitle

\section{Introduction}\label{sec:intro}

Firey \cite{Firey} introduced the Gauss curvature flow as a model for the wearing of convex stones. Its power-law version is usually called the $\alpha$-Gauss curvature flow, or $\alpha$-GCF. We consider the evolution of smooth, closed, strictly convex hypersurfaces $M^n\subset\R^{n+1}$ given by
\begin{equation}\label{eq:flow}
    \frac{\partial X}{\partial t}
    =-K^\alpha\nu,\qquad \alpha>0,
\end{equation}
where $K$ is the Gauss curvature and $\nu$ is the outward unit normal.
For every $\alpha>0$, the $\alpha$-GCF admits a unique smooth solution starting from any smooth, closed, strictly convex hypersurface, and the solution contracts to a point in finite time. See \cite{Tso85} for the classical case $\alpha=1$ and \cite{And00} for general $\alpha>0$.
The asymptotic behaviour of the appropriately rescaled flow has been studied extensively. In the affine case $\alpha=1/(n+2)$, which is invariant under special linear transformations, the rescaled flow converges to an origin-centred ellipsoid \cite{And96}.
For $\alpha>1/(n+2)$, convergence of the normalized flow to a self-similar profile was established in a series of works \cites{And99,And00,AGN16,GN17}. Moreover, Brendle, Choi, and Daskalopoulos \cite{BCD17} proved that in the super-affine range $\alpha>1/(n+2)$, the only smooth, closed, strictly convex homothetically shrinking profile is the round sphere. Interested readers may see \cites{GaoLiMa,GaoLiWang,IvakiMilman} etc. for more uniqueness results of self-similar solutions to curvature flows.

After placing the centre of homothety at the origin and rescaling, a homothetically shrinking solution satisfies
\begin{equation}\label{eq:shrinker}
    K^\alpha=\ip{X}{\nu}.
\end{equation}
In Gauss-map coordinates, \eqref{eq:shrinker} is equivalent to the isotropic $L_p$-Minkowski problem 
\begin{equation}\label{eq:LpMinkowski}
    \det(\nabla^2 s+sg)=s^{p-1} \qquad \text{on } \mathbb{S}^n
\end{equation}
with $p=1-1/\alpha$. The unit sphere is a solution for every $\alpha>0$. 
A natural question is for which exponents in the sub-affine range $\alpha\in(0,\frac{1}{n+2})$ there exist strictly convex non-spherical shrinkers, and what symmetries such solutions can admit. The existence of such a shrinker implies nonuniqueness for the isotropic $L_p$-Minkowski problem with $p<-(n+1)$.

In the plane, Andrews \cite{And03} classified all sub-affine shrinkers. The unit circle is the only normalized shrinker for $\alpha\in[\frac{1}{8},\frac{1}{3})$. For $\alpha\in(0,\frac{1}{8})$, there is, up to rotation, exactly one normalized noncircular shrinker with $k$-fold rotational symmetry for each integer $k\geq3$ satisfying $\alpha<1/(k^2-1)$. In higher dimensions, the second author \cite{Wan}, Liu and Lu \cite{LiuLu}, and Rajpal \cite{Rajpal} showed that the unit sphere is the unique normalized shrinker for $\alpha$ sufficiently close to $1/(n+2)$ from below, without any symmetry assumption.

In $\mathbb{R}^{n+1}$ with $n\geq 2$, Andrews \cite{And00} constructed non-spherical shrinkers with irreducible symmetry groups, including the rotation group of a regular simplex for $0<\alpha<\alpha_*:=1/[2(n+3)]$.
Using an affine-boosted flow, Andrews and Rajpal \cite{AR} constructed non-spherical shrinkers invariant under any prescribed closed subgroup of $O(n+1)$ acting non-transitively on $\mathbb S^n$, for all sufficiently small $\alpha$ depending on the subgroup. In particular, they obtained $O(n)$-axisymmetric non-spherical shrinkers for every $0<\alpha<\alpha_*$.
For $n\geq 7$, Liu and Lu \cite{LiuLu} used a Lyapunov-Schmidt reduction to construct non-spherical shrinkers with full regular-simplex symmetry for $\alpha$ just above $\alpha_*$.

In this paper, we use local bifurcation theory to construct non-spherical axisymmetric shrinkers of \eqref{eq:shrinker}.
We fix a unit vector $e\in\R^{n+1}$ and identify $O(n)$ with the subgroup of $O(n+1)$ fixing $e$. By \emph{axial symmetry} we mean invariance under this subgroup. For $n\geq2$, it includes the continuous group of rotations fixing $e$. For $n=1$, it is reflection symmetry across the line spanned by $e$.
We write $z=\ip{x}{e}$ for $x\in\Sph$. 

The spherical linearization of the support function equation is singular precisely at the exponents
\begin{equation}\label{eq:critical-intro}
    \alpha_\ell=\frac{1}{(\ell-1)(n+\ell)},\qquad \ell\geq2.
\end{equation}
The first value $\alpha_2=1/(n+2)$ is the affine exponent.
Our first result describes the local axisymmetric solution set at each of the values in \eqref{eq:critical-intro}.

\begin{thm}\label{thm:branches}
    Let $n\ge1$ and $\ell\ge2$, and let $Y_\ell$ be a nonzero axisymmetric spherical harmonic of degree $\ell$. Fix $0<\beta<1$.
    In the axisymmetric class, for each sufficiently small $t$, there exists a solution $s_{\ell,t}$ to \eqref{eq:LpMinkowski} at $\alpha_{\ell,t}$, where $(s_{\ell,t},\alpha_{\ell,t})$ depends real-analytically on $t$ in $C^{2,\beta}(\Sph)\times\R$ satisfying
    \begin{equation}\label{eq:amplitude-intro}
        s_{\ell,t}=1+tY_\ell+O(t^2),
        \qquad
        \alpha_{\ell,t}=\alpha_\ell+O(t),
        \qquad
        \int_{\Sph}(s_{\ell,t}-1)Y_\ell\,d\sigma= t\int_{\Sph}Y_\ell^2\,d\sigma.
    \end{equation}
    Moreover, for sufficiently small $t\ne0$, the solutions are strictly spherically convex and non-constant. 
    For $\ell=2$, the solutions are ellipsoids at $\alpha=\alpha_2$. For $\ell\geq3$, the solutions with $t\ne0$ are non-ellipsoidal.
\end{thm}

The largest non-affine exponent in \eqref{eq:critical-intro} is
\[
    \alpha_*=\alpha_3=\frac{1}{2(n+3)}.
\]
It is the upper endpoint of the interval on which Andrews and Rajpal \cite{AR}*{Corollary~9.3} proved axisymmetric existence.
This leads to the following question:
\begin{quote}
\emph{On which side of $\alpha_*$ do non-spherical axisymmetric solutions bifurcate from the unit sphere?}
\end{quote}

Liu and Lu \cite{LiuLu}*{Theorem 1.2} established existence just to the right of this same exponent in ambient dimension at least eight. Their solutions have the full orthogonal symmetry of a centred regular simplex, including its orientation-reversing symmetries. In the notation of the present paper, their bifurcation exponent for the isotropic $L_p$-Minkowski equation is $p_*=-2n-5$. Their Lyapunov-Schmidt reduction uses the simplex-invariant cubic harmonic. The axisymmetric invariant cubic is a different harmonic, and the resulting quadratic parameter coefficient changes sign at a different dimension.

\begin{thm}\label{thm:direction}
    Choose
    \[
        Y_3(z)=\psi(z)=z^3-\frac{3}{n+3}z
    \]
    in Theorem~\ref{thm:branches}. The exponent of the cubic axisymmetric branch satisfies
    \begin{equation}\label{eq:alpha-expansion}
        \alpha_{3,t}=\alpha_*+A_{2,\mathrm{ax}}(n)t^2+O(t^4),
    \end{equation}
    where
    \begin{equation}\label{eq:A-coefficient}
        A_{2,\mathrm{ax}}(n)=\frac{9(n+2)(n+4)P(n)}{(n+3)^4(n+6)(n+7)(n+8)(n+9)(n+11)}
    \end{equation}
    and
    \[
        P(n)=2n^5+4n^4-191n^3-658n^2-1221n-1296.
    \]
    For each $n$, there exists $\delta_n>0$ such that every exponent in the indicated interval admits a non-ellipsoidal axisymmetric shrinker on this branch:
    \begin{equation}\label{eq:intervals}
        \begin{cases}
            (\alpha_*-\delta_n,\alpha_*),&1\leq n\leq10,\\
            (\alpha_*,\alpha_*+\delta_n),&n\geq11.
        \end{cases}
    \end{equation}
     In particular, this local branch on the $\alpha>\alpha_*$ side first occurs in $\R^{12}$, bifurcating at $\alpha_*=1/28$.
\end{thm}

\begin{figure}[!htbp]
\centering
\begin{tikzpicture}[
    x=2.45cm,y=2.45cm,
    axis/.style={gray!75!black,thin,-{Stealth[length=2mm]}},
    mesh/.style={blue!57!black,thin},
    profile/.style={blue!57!black,thick},
    sphere/.style={gray!85!black,densely dashed,thin}
]
\path[use as bounding box] (-1.99,-2.15) rectangle (1.99,1.42);

\draw[axis] (-1.68,-1.31) -- (0.61,-1.76) node[right,font=\small] {$x_1$};
\draw[axis] (-1.68,-1.31) -- (-0.79,-0.79)
    node[below right,font=\small] {$x_2$};
\draw[axis] (-1.68,-1.31) -- (-1.68,1.22) node[above,font=\small] {$z$};

\def\sectionoutline{
  (0.99984,-0.01927) (0.99415,0.08844) (0.97643,0.20003) (0.94600,0.31348) (0.90273,0.42614)
  (0.84725,0.53502) (0.78091,0.63719) (0.70568,0.73013) (0.62379,0.81208) (0.53745,0.88205)
  (0.44857,0.93983) (0.35858,0.98572) (0.26844,1.02037) (0.17859,1.04447) (0.08916,1.05865)
  (0.00000,1.06333) (-0.08916,1.05865) (-0.17859,1.04447) (-0.26844,1.02037) (-0.35858,0.98572)
  (-0.44857,0.93983) (-0.53745,0.88205) (-0.62379,0.81208) (-0.70568,0.73013) (-0.78091,0.63719)
  (-0.84725,0.53502) (-0.90273,0.42614) (-0.94600,0.31348) (-0.97643,0.20003) (-0.99415,0.08844)
  (-0.99984,-0.01927) (-0.99452,-0.12178) (-0.97924,-0.21846) (-0.95496,-0.30919) (-0.92234,-0.39423)
  (-0.88172,-0.47397) (-0.83311,-0.54882) (-0.77623,-0.61904) (-0.71059,-0.68463) (-0.63565,-0.74527)
  (-0.55094,-0.80023) (-0.45635,-0.84837) (-0.35232,-0.88826) (-0.24007,-0.91830) (-0.12168,-0.93702)
  (-0.00000,-0.94339) (0.12168,-0.93702) (0.24007,-0.91830) (0.35232,-0.88826) (0.45635,-0.84837)
  (0.55094,-0.80023) (0.63565,-0.74527) (0.71059,-0.68463) (0.77623,-0.61904) (0.83311,-0.54882)
  (0.88172,-0.47397) (0.92234,-0.39423) (0.95496,-0.30919) (0.97924,-0.21846) (0.99452,-0.12178)
}
\begin{scope}
  \clip plot[smooth cycle] coordinates {\sectionoutline};
  \shade[ball color=blue!21!white] (0,0) circle[radius=1.18];
  \draw[mesh] plot[domain=61.486:118.514,samples=35,variable=\a]
    ({0.44296*cos(\a)},{-0.79087-0.15150*sin(\a)});
  \draw[mesh] plot[domain=28.316:151.684,samples=35,variable=\a]
    ({0.66577*cos(\a)},{-0.67093-0.22771*sin(\a)});
  \draw[mesh] plot[domain=16.217:163.783,samples=35,variable=\a]
    ({0.82528*cos(\a)},{-0.52168-0.28226*sin(\a)});
  \draw[mesh] plot[domain=8.671:171.329,samples=35,variable=\a]
    ({0.93281*cos(\a)},{-0.34656-0.31904*sin(\a)});
  \draw[mesh] plot[domain=2.747:177.253,samples=35,variable=\a]
    ({0.99165*cos(\a)},{-0.13816-0.33917*sin(\a)});
  \draw[mesh] plot[domain=-2.747:182.747,samples=35,variable=\a]
    ({0.99080*cos(\a)},{0.10876-0.33887*sin(\a)});
  \draw[mesh] plot[domain=-8.671:188.671,samples=35,variable=\a]
    ({0.91290*cos(\a)},{0.37966-0.31223*sin(\a)});
  \draw[mesh] plot[domain=-16.217:196.217,samples=35,variable=\a]
    ({0.75689*cos(\a)},{0.63374-0.25887*sin(\a)});
  \draw[mesh] plot[domain=-28.316:208.316,samples=35,variable=\a]
    ({0.55026*cos(\a)},{0.82884-0.18820*sin(\a)});
  \draw[mesh] plot[domain=-61.486:241.486,samples=35,variable=\a]
    ({0.32802*cos(\a)},{0.95027-0.11219*sin(\a)});
  \draw[mesh] plot[domain=-90.000:270.000,samples=35,variable=\a]
    ({0.10835*cos(\a)},{1.00603-0.03706*sin(\a)});
  \draw[mesh] plot[smooth] coordinates {
  (0.75578,0.67050) (0.70881,0.72605) (0.65882,0.77691) (0.60648,0.82275) (0.55245,0.86341)
  (0.49731,0.89885) (0.44155,0.92917) (0.38556,0.95455) (0.32963,0.97521) (0.27392,0.99140)
  (0.21855,1.00337) (0.16353,1.01133) (0.10882,1.01546) (0.05435,1.01590) (0.00000,1.01272)
  };
  \draw[mesh] plot[smooth] coordinates {
  (0.97077,-0.25467) (0.99063,-0.14600) (0.99577,-0.02724) (0.98382,0.10060) (0.95269,0.23471)
  (0.90144,0.37044) (0.83102,0.50188) (0.74439,0.62313) (0.64588,0.72952) (0.54018,0.81840)
  (0.43128,0.88914) (0.32192,0.94251) (0.21352,0.97999) (0.10636,1.00305) (0.00000,1.01272)
  };
  \draw[mesh] plot[smooth] coordinates {
  (0.63908,-0.74277) (0.73314,-0.65798) (0.80615,-0.55888) (0.86009,-0.44400) (0.89448,-0.31046)
  (0.90614,-0.15597) (0.89009,0.01863) (0.84200,0.20675) (0.76146,0.39579) (0.65390,0.57070)
  (0.52888,0.71947) (0.39614,0.83663) (0.26238,0.92246) (0.13038,0.98012) (0.00000,1.01272)
  };
  \draw[mesh] plot[smooth] coordinates {
  (0.36816,-0.88298) (0.47651,-0.82798) (0.56120,-0.75002) (0.62566,-0.65201) (0.67211,-0.53268)
  (0.70010,-0.38828) (0.70619,-0.21556) (0.68522,-0.01616) (0.63358,0.19942) (0.55306,0.41248)
  (0.45155,0.60325) (0.33944,0.75917) (0.22486,0.87720) (0.11163,0.96031) (0.00000,1.01272)
  };
  \draw[mesh] plot[smooth] coordinates {
  (0.18270,-0.92896) (0.25714,-0.89770) (0.31571,-0.83622) (0.36040,-0.75028) (0.39317,-0.64054)
  (0.41443,-0.50361) (0.42254,-0.33503) (0.41426,-0.13395) (0.38670,0.09123) (0.34006,0.32141)
  (0.27891,0.53346) (0.21006,0.71071) (0.13918,0.84767) (0.06907,0.94680) (0.00000,1.01272)
  };
  \draw[mesh] plot[smooth] coordinates {
  (0.03491,-0.94287) (0.05096,-0.92244) (0.06363,-0.86863) (0.07331,-0.78824) (0.08043,-0.68276)
  (0.08513,-0.54915) (0.08712,-0.38258) (0.08571,-0.18137) (0.08027,0.04703) (0.07077,0.28356)
  (0.05814,0.50391) (0.04382,0.68983) (0.02904,0.83473) (0.01441,0.94078) (0.00000,1.01272)
  };
  \draw[mesh] plot[smooth] coordinates {
  (-0.10631,-0.93854) (-0.15331,-0.91446) (-0.19037,-0.85806) (-0.21867,-0.77579) (-0.23947,-0.66888)
  (-0.25314,-0.53416) (-0.25873,-0.36691) (-0.25427,-0.16571) (-0.23788,0.06166) (-0.20956,0.29612)
  (-0.17207,0.51375) (-0.12965,0.69680) (-0.08591,0.83907) (-0.04263,0.94280) (-0.00000,1.01272)
  };
  \draw[mesh] plot[smooth] coordinates {
  (-0.26819,-0.91194) (-0.36404,-0.87020) (-0.43921,-0.80140) (-0.49651,-0.71014) (-0.53831,-0.59623)
  (-0.56477,-0.45606) (-0.57343,-0.28558) (-0.55993,-0.08494) (-0.52073,0.13656) (-0.45659,0.35986)
  (-0.37380,0.56316) (-0.28131,0.73149) (-0.18638,0.86042) (-0.09251,0.95268) (-0.00000,1.01272)
  };
  \draw[mesh] plot[smooth] coordinates {
  (-0.48951,-0.83291) (-0.59825,-0.76293) (-0.68303,-0.67460) (-0.74718,-0.56866) (-0.79208,-0.44275)
  (-0.81612,-0.29332) (-0.81486,-0.11861) (-0.78290,0.07761) (-0.71756,0.28351) (-0.62221,0.48143)
  (-0.50602,0.65473) (-0.37979,0.79402) (-0.25156,0.89789) (-0.12493,0.96952) (-0.00000,1.01272)
  };
  \draw[mesh] plot[smooth] coordinates {
  (-0.81438,-0.57363) (-0.87807,-0.47608) (-0.92544,-0.36607) (-0.95559,-0.24146) (-0.96575,-0.10089)
  (-0.95198,0.05469) (-0.91075,0.22054) (-0.84107,0.38793) (-0.74603,0.54601) (-0.63230,0.68511)
  (-0.50790,0.79940) (-0.37958,0.88741) (-0.25148,0.95065) (-0.12508,0.99170) (-0.00000,1.01272)
  };
  \draw[mesh] plot[smooth] coordinates {
  (-0.96606,0.24436) (-0.93539,0.34292) (-0.89373,0.44053) (-0.84169,0.53477) (-0.78046,0.62327)
  (-0.71172,0.70404) (-0.63738,0.77567) (-0.55931,0.83740) (-0.47918,0.88903) (-0.39826,0.93083)
  (-0.31743,0.96336) (-0.23716,0.98726) (-0.15759,1.00315) (-0.07862,1.01153) (-0.00000,1.01272)
  };
\end{scope}
\draw[sphere] (0,0) circle[radius=1];
\draw[profile] plot[smooth cycle] coordinates {\sectionoutline};

\node[font=\small,anchor=north] at (0,-1.96) {%
  \tikz[baseline=-.55ex]\draw[profile] (0,0)--(.38,0);\, Axial section
  \qquad
  \tikz[baseline=-.55ex]\draw[sphere] (0,0)--(.38,0);\, Unit sphere};
\end{tikzpicture}
\caption{Axial section of a shrinker in $\R^{12}$ at $\alpha\simeq0.03571848>\alpha_*=1/28$.}
\label{fig:meridian}
\end{figure}
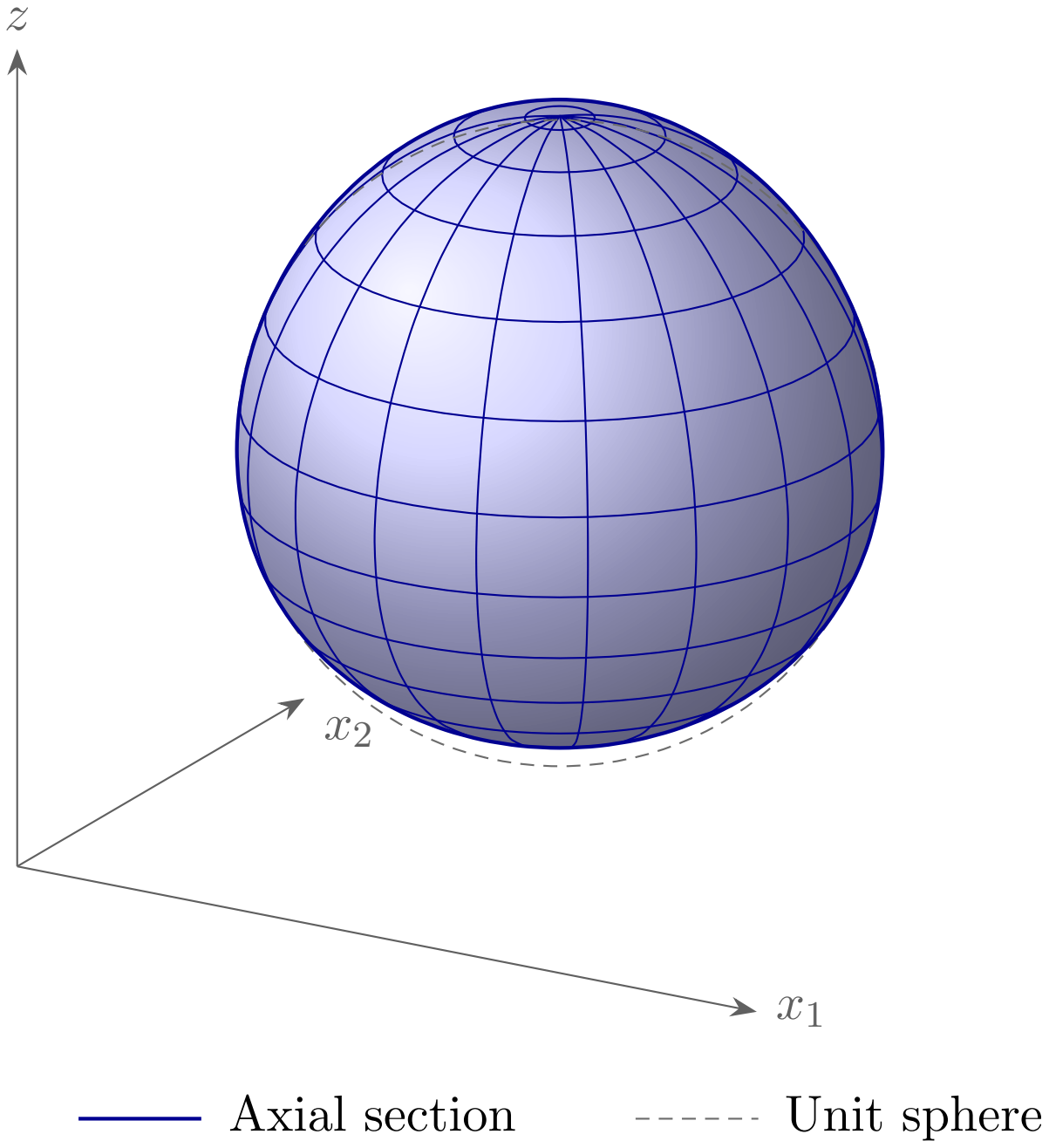

For $1\leq n\leq10$, the local cubic branch gives near-spherical solutions with a prescribed leading harmonic in a range where axisymmetric existence is already known. For $n\geq11$, the branch enters the interval above $\alpha_*$.
Theorem \ref{thm:direction} yields the following corollary immediately.

\begin{cor}\label{cor:coexistence}
    When $n\geq 11$, there exists a non-spherical axisymmetric shrinker of the $\alpha$-Gauss curvature flow in $\R^{n+1}$ for every $\alpha\in(\alpha_*,\alpha_*+\delta_n)$.
\end{cor}

Figure~\ref{fig:meridian} illustrates a non-spherical shrinker on the cubic axisymmetric branch in $\R^{12}$ for an exponent $\alpha>\alpha_*$. The surface shown is the section by a three-dimensional linear subspace containing the symmetry axis.

Our approach is inspired by Anada \cite{Anada}, who used bifurcation from the sphere to construct non-spherical shrinkers for powers of the harmonic mean curvature. The support function equation in that setting is semilinear. 
For the flow \eqref{eq:flow}, the corresponding equation is fully nonlinear. Restricting to the axisymmetric class makes each spherical eigenvalue simple. A Lyapunov-Schmidt reduction then solves the equation on the orthogonal complement of the critical harmonic and reduces the remaining equation to a scalar one.

Along the degree-three branch, reflection across the equatorial hyperplane reverses the sign of the amplitude and leaves the exponent $\alpha$ unchanged. Thus $\alpha$ is an even function of the amplitude.
The coefficient of its quadratic term is determined by the third-order solvability condition, which includes both the coupling of the critical harmonic with the second-order support function correction and the direct cubic terms in the support function equation.

This paper is organized as follows.
Section~\ref{sec:prelim} recalls the support function formulation and the axisymmetric spectrum. Section~\ref{sec:bifurcation} proves Theorem~\ref{thm:branches}. Section~\ref{sec:cubic} determines the direction of the cubic branch and proves Corollary~\ref{cor:coexistence}. Section~\ref{sec:shooting} gives a second construction of the cubic branch by shooting from the two poles.

\begin{ack}
    S. Gao was supported in part by the National Natural Science Foundation of China [grant number 12301067], the Guangxi Natural Science Foundation [grant numbers 2025GXNSFAA069291 and 2025GXNSFAA069316], and the Inclusive Support Policies for the Second Batch of Guangxi Qingmiao Talents. Y. Wan was supported by Hong Kong RGC grants No. 14300623, No. 14304225, and No. 14308325. 
\end{ack}

\section{Preliminaries}\label{sec:prelim}

\subsection{Support functions and homothetic shrinkers}

We denote by $g$, $\nabla$ and $\nabla^2$ the round metric on $\Sph$, its Levi-Civita connection and the Hessian operator, respectively. 

The support function $s$ of a smooth strictly convex hypersurface, parametrized by its outward normal $x\in\Sph$, gives the inverse Gauss map
\begin{equation}\label{eq:gauss}
    X(x)=s(x)x+\nabla s(x),
\end{equation}
where $X$ is the position vector of the hypersurface. The eigenvalues of $g^{-1}(\nabla^2s+sg)$ are the principal radii of curvature. In particular, the Gauss curvature $K=(\det g^{-1}(\nabla^2s+sg))^{-1}$.
Conversely, a smooth positive function $s$ on $\mathbb{S}^n$ with $g^{-1}(\nabla^2s+sg)>0$ is the support function of a smooth closed strictly convex hypersurface containing the origin, with inverse Gauss map \eqref{eq:gauss}.
The equation of self-similar solution of $\alpha$-Gauss curvature flow can be written as
\begin{equation}\label{eq:MA}
    \det(g^{-1}(\nabla^2s+sg))=s^{-q} \qquad \text{on } \mathbb{S}^n
\end{equation}
with $q=1/\alpha$ for $s>0$ and $g^{-1}(\nabla^2s+sg)>0$.

\subsection{The spherical linearization}

We define the Laplace-Beltrami operator $\Delta$ on $\Sph$ by $\Delta s=\operatorname{tr}(g^{-1}\nabla^2s)$. Recall that, on a convex surface, the harmonic mean curvature of the two principal curvatures is $2/(\Delta s+2s)$.
The equation of self-similar solution for the corresponding power flow (studied by Anada \cite{Anada}) is
\[
    \Delta s+2s=2s^{-1/\alpha}.
\]
Its linearization at $s=1$ is $\Delta+2+2/\alpha$. 

The linearized Gauss curvature equation below has a similar spectral structure, while its higher variations involve the principal radii separately.

Write $s=1+u$ and set
\[
    \mathcal B_u=g^{-1}(\nabla^2u+ug).
\]
On the open set where $1+u>0$ and $I+\mathcal B_u>0$, equation \eqref{eq:MA} is equivalent to
\begin{equation}\label{eq:F}
    F(u,q)=\log\det(I+\mathcal B_u)+q\log(1+u)=0.
\end{equation}
This is a real-analytic map from an open subset of $C^{2,\beta}(\Sph)\times\R$ into $C^{0,\beta}(\Sph)$. It commutes with the orthogonal action on the sphere and satisfies $F(0,q)=0$. Differentiation at $u=0$ gives
\begin{equation}\label{eq:L}
    L_q=D_uF(0,q)=\Delta+n+q.
\end{equation}

Let $\mathcal H_\ell$ denote the spherical harmonics of degree $\ell$. The eigenvalue of $-\Delta$ on $\mathcal H_\ell$ is
\[
    \lambda_\ell=\ell(\ell+n-1).
\]
For $q>0$, the operator $L_q$ is singular precisely at
\begin{equation}\label{eq:q}
    q_\ell=\lambda_\ell-n=(\ell-1)(n+\ell),\qquad \ell\geq2.
\end{equation}
For all other $q>0$, the implicit function theorem implies that $s=1$ is the unique solution in a neighborhood of $1$ in $C^{2,\beta}(\Sph)$.

\subsection{The axisymmetric radius operator}

The $O(n)$-invariant functions depend only on $z=\ip{x}{e}$, where $e\in\R^{n+1}$ is a fixed unit vector.
The invariant part of each $\mathcal H_\ell$ is one-dimensional and is generated by a zonal harmonic $Y_\ell$. For $n\geq2$, these are the Gegenbauer harmonics. Equivalently, they are the polynomial solutions, one per degree up to a scalar factor, of
\[
    (1-z^2)Y_\ell''-nzY_\ell'+\lambda_\ell Y_\ell=0.
\]
For $n=1$ the invariant harmonic is $\cos(\ell\theta)$ in the coordinate $z=\cos\theta$. In all dimensions, $Y_\ell(-z)=(-1)^\ell Y_\ell(z)$.

Since $\nabla^2 z=-zg$ and $|\nabla z|^2=1-z^2$, the eigenvalues of $\mathcal B_f$ for a function $f=f(z)$ are
\begin{equation}\label{eq:radii}
    a_f=(1-z^2)f''-zf'+f,\qquad b_f=f-zf',
\end{equation}
with respective multiplicities $1$ and $n-1$. For $n=1$ only $a_f$ occurs. The spherical Laplacian is
\begin{equation}\label{eq:lap-ax}
    \Delta f=(1-z^2)f''-nzf'.
\end{equation}
Consequently, the axisymmetric form of \eqref{eq:MA} is
\begin{equation*}
    a_sb_s^{n-1}=s^{-q}.
\end{equation*}
From \eqref{eq:radii}, we have
\begin{equation}\label{eq:ode}
    (1-z^2)s''=s^{-q}b_s^{\,1-n}-b_s,\qquad -1<z<1.
\end{equation}
It is clear that $a_s=b_s=s\mp s'$ at the poles $z=\pm 1$.
Consequently,
\begin{equation}\label{eq:pole}
    s(1)- s'(1)=s(1)^{-q/n},\quad s(-1)+ s'(-1)=s(-1)^{-q/n}.
\end{equation}
We work on the sphere for the bifurcation proof, so smoothness at the poles follows from elliptic regularity.

\section{Bifurcation at the spherical exponents}\label{sec:bifurcation}

\begin{proof}[Proof of Theorem~\ref{thm:branches}]
Let $\avg{f}$ denote the spherical mean. We use $\ip{f}{h}=\avg{fh}$ for the corresponding $L^2$ inner product.

Fix $\ell\geq2$ and restrict \eqref{eq:F} to the axisymmetric H\"older spaces. Let $\Pi$ be the $L^2$-orthogonal projection onto $\R Y_\ell$. At $q=q_\ell$, the kernel of $L_{q_\ell}$ in this class is $\R Y_\ell$. By self-adjointness, the Fredholm alternative and Schauder estimates, $L_{q_\ell}$ is an isomorphism from the $C^{2,\beta}$ complement of $Y_\ell$ to the corresponding $C^{0,\beta}$ complement. The same isomorphism holds for $q$ close to $q_\ell$. In particular,
\[
    \left.\partial_q L_q\right|_{q=q_\ell}Y_\ell
    =Y_\ell\notin\operatorname{Range}(L_{q_\ell}),
\]
which is the transversality condition of Crandall and Rabinowitz \cite{CR71}.

For completeness, write $u=tY_\ell+w$ with $\Pi w=0$. The analytic implicit function theorem applied to
\[
    (I-\Pi)F(tY_\ell+w,q)=0
\]
gives a unique analytic $w=w(t,q)$ with $w(0,q)=0$. Differentiation at $t=0$, using $L_qY_\ell=(q-q_\ell)Y_\ell$, gives $\partial_t w(0,q)=0$.
The remaining equation for $t\ne0$ is
\begin{equation}\label{eq:reduced}
    \frac{\ip{F(tY_\ell+w(t,q),q)}{Y_\ell}}
    {t\avg{Y_\ell^2}}=0.
\end{equation}
The left-hand side extends analytically to $t=0$, where it equals $q-q_\ell$. Its $q$ derivative at $(0,q_\ell)$ is one.
A second application of the implicit function theorem gives $q=q_\ell(t)$ and proves \eqref{eq:amplitude-intro} with $\alpha_{\ell,t}=1/q_\ell(t)$. The uniqueness in both implicit function arguments describes all nearby solutions in the axisymmetric class. In particular, when $t=0$ the range equation forces $w=0$.

Positivity of $s_{\ell,t}$ and $g^{-1}(\nabla^2s_{\ell,t}+s_{\ell,t}g)>0$ follows from convergence to the sphere in $C^{2,\beta}$. Equation \eqref{eq:F} is uniformly elliptic along these small solutions.
Elliptic regularity and \eqref{eq:gauss} give the claimed smooth, closed, strictly convex hypersurfaces. Since the support function of any sphere is affine, the projection in \eqref{eq:amplitude-intro} excludes spheres.

To identify the affine branch, let $\Lambda$ be a positive definite symmetric matrix and write $s_\Lambda(x)=(x^T\Lambda x)^{1/2}$. The radius tensor of $s_\Lambda$ is $s_\Lambda^{-1}$ times the Schur complement of the normal entry of $\Lambda$ in a frame completed by $x$. Hence
\begin{equation}\label{eq:ellipsoid}
    \det (g^{-1}(\nabla^2s_\Lambda+s_\Lambda g))=(\det \Lambda)s_\Lambda^{-(n+2)}.
\end{equation}
The axisymmetric ellipsoids with $\Lambda=\operatorname{diag}(a,\ldots,a,a^{-n})$ in an orthonormal frame with last vector $e$ solve \eqref{eq:MA} at $q=n+2$.
Their derivatives at $a=1$ span the invariant degree-two harmonics, since
\[
    \left.\frac{d}{da}s_\Lambda(z)\right|_{a=1}
    =\frac{1-(n+1)z^2}{2}.
\]
Their degree-two amplitudes therefore fill an interval about zero. Local uniqueness in \eqref{eq:reduced} identifies them with the entire degree-two branch near the sphere.

For a translated ellipsoid the linear part of its support function contributes zero to $\nabla^2s+sg$. The determinant of its radius tensor is therefore even under the antipodal map.
By \eqref{eq:MA} and $q>0$, the support function of a normalized ellipsoidal shrinker is itself even, so the translation vanishes.
For a non-spherical centred ellipsoid, \eqref{eq:ellipsoid} then forces $q=n+2$. Since $q_\ell\ne n+2$ for $\ell\geq3$, the nonconstant profiles in those branches are non-ellipsoidal for sufficiently small $t$.
\end{proof}

\begin{rem}\label{rem:parity}
    For odd $\ell$, reflection in the hyperplane perpendicular to $e$ sends $Y_\ell(z)$ to $-Y_\ell(z)$ and preserves \eqref{eq:F}. The uniqueness of the reduced branch implies
    \[
        s_{\ell,-t}(z)=s_{\ell,t}(-z),\qquad
        \alpha_{\ell,-t}=\alpha_{\ell,t}.
    \]
    For even $\ell$, the same reflection fixes the amplitude and hence gives $s_{\ell,t}(z)=s_{\ell,t}(-z)$.
\end{rem}

\section{Direction of the cubic branch}\label{sec:cubic}

Set $q_*=q_3=2(n+3)$ and $L_{q_*}=\Delta+3(n+2)$.  
The function
\[
    \psi(z)=z^3-\frac{3}{n+3}z
\]
is a degree-three zonal spherical harmonic, which satisfies $L_{q_*}\psi=0$.

We also abbreviate $(s_{3,t},q_3(t))$ by $(s_t,q_t)$.
We use the amplitude parameter $t$ from Theorem~\ref{thm:branches} with $Y_3=\psi$, i.e.
\[
\int_{\Sph}(s_t-1)\psi\,d\sigma
=t\int_{\Sph}\psi^2\,d\sigma.
\]
Since the branch is real analytic in $C^{2,\beta}(\Sph)\times\R$, we may expand its two components as
\[
    s_t=1+\sum_{j\geq1}U_j t^j,
    \qquad
    q_t=q_*+\sum_{j\geq1}Q_jt^j,
\]
where each $U_j$ belongs to $C^{2,\beta}(\Sph)$.
The normalization of the amplitude parameter identifies the first-order support correction with the critical harmonic, so that $U_1=\psi$. We write $W=U_2$ for the second-order support correction.

For the cubic branch, Remark~\ref{rem:parity} gives
\[
    s_{-t}(z)=s_t(-z),
    \qquad
    q_{-t}=q_t.
\]
The second identity shows that $q_t$ is an even analytic function of $t$. Consequently, all its odd-order coefficients vanish, so the first possible variation of $q_t$ is quadratic. We denote its quadratic coefficient by $b_{2,\mathrm{ax}}$.

To determine the parity of the support corrections, we substitute the analytic expansion into the first identity. Comparing the coefficients of $t^j$ yields
\[
    U_j(-z)=(-1)^jU_j(z),
    \qquad j\geq1.
\]
In particular, $\psi$ is odd, consistently with its explicit formula, while $W$ is even. More generally, the support corrections alternate between odd and even functions according to their order.

Combining these observations, we obtain
\begin{equation}\label{eq:expansion}
    s_t=1+t\psi+t^2W+O(t^3),
    \qquad
    q_t=q_*+b_{2,\mathrm{ax}}t^2+O(t^4).
\end{equation}
Here $W$ is even in $z$. The support function remainder is $O(t^3)$ in $C^{2,\beta}(\Sph)$, rather than merely pointwise; that is,
\[
    \left\|s_t-1-t\psi-t^2W\right\|_{C^{2,\beta}(\Sph)}
    =O(|t|^3).
\]
This Banach-space estimate allows us to substitute the expansion into the support function equation and compare coefficients order by order.

\subsection{The second-order profile}

By \eqref{eq:radii}, we have
\[
    a_\psi=6z-8z^3,\qquad b_\psi=-2z^3.
\]
In the axisymmetric class \eqref{eq:F} is the equation
\[ \log a_s+(n-1)\log b_s+q\log s=0. \]

Since $a_s$ and $b_s$ depend linearly on $s$, and $a_1=b_1=1$,
we have
\[
    a_{s_t}=1+t a_\psi+t^2a_W+O(t^3),
    \qquad
    b_{s_t}=1+t b_\psi+t^2b_W+O(t^3).
\]
Using $\log(1+x)=x-\frac12x^2+O(x^3)$, we obtain
\[
    \log a_{s_t}
    =t a_\psi+t^2\left(a_W-\frac12a_\psi^2\right)+O(t^3).
\]
Moreover, $q_t-q_*=O(t^2)$ and $\log s_t=O(t)$, so
\[
    (q_t-q_*)\log s_t=O(t^3).
\]
Thus, to second order, we may replace $q_t$ by $q_*$ in the
remaining term, giving
\[
    q_t\log s_t
    =tq_*\psi+t^2q_*\left(W-\frac12\psi^2\right)+O(t^3).
\]

Adding these expansions yields
\[
\begin{aligned}
    0={}&t\Bigl[a_\psi+(n-1)b_\psi+q_*\psi\Bigr]\\
    &+t^2\Bigl[
        a_W+(n-1)b_W+q_*W
        -\frac12\bigl(
            a_\psi^2+(n-1)b_\psi^2+q_*\psi^2
        \bigr)
    \Bigr]+O(t^3).
\end{aligned}
\]
For every $f$, the definitions of $a_f$ and $b_f$ imply
\[
    a_f+(n-1)b_f=\Delta f+nf.
\]
Consequently, the coefficient of $t$ is
\[
    a_\psi+(n-1)b_\psi+q_*\psi
    =L_{q_*}\psi=0,
\]
since $\psi$ spans the critical kernel. The coefficient of $t^2$
must also vanish, which gives
\begin{equation}\label{eq:W}
    L_{q_*}W=
    \frac12\bigl(a_\psi^2+(n-1)b_\psi^2+q_*\psi^2\bigr).
\end{equation}
The right-hand side is an even polynomial of degree six. 

We first compute the right-hand side of \eqref{eq:W}. Since
\[
    a_\psi^2=36z^2-96z^4+64z^6,
    \qquad
    (n-1)b_\psi^2=4(n-1)z^6,
\]
and
\[
\begin{aligned}
    q_*\psi^2
    &=2(n+3)\left(z^3-\frac{3}{n+3}z\right)^2\\
    &=\frac{18}{n+3}z^2-12z^4+2(n+3)z^6,
\end{aligned}
\]
we have
\[
    \frac12\left(a_\psi^2+(n-1)b_\psi^2+q_*\psi^2\right)
    =\frac{9(2n+7)}{n+3}z^2-54z^4+3(n+11)z^6.
\]
Thus \eqref{eq:W} becomes
\begin{equation}\label{eq:Lq*W=}
    L_{q_*}W
    =\frac{9(2n+7)}{n+3}z^2-54z^4+3(n+11)z^6.
\end{equation}

\begin{lem}\label{lem:even-kernel}
The operator $L_{q_*}$ has trivial kernel in the even axisymmetric
function class. More precisely, if $f\in C^{2,\beta}(\Sph)$ is
axisymmetric, satisfies $f(-z)=f(z)$, and $L_{q_*}f=0$, then $f=0$.
In particular, the restriction of $L_{q_*}$ to
$\operatorname{span}\{1,z^2,z^4,z^6\}$ is invertible.
\end{lem}

\begin{proof}
In the axisymmetric function class, the critical kernel is
$\ker L_{q_*}=\R\psi$. Thus any axisymmetric $f$ satisfying
$L_{q_*}f=0$ must have the form $f=c\psi$ for some constant $c$.
If $f$ is also even, then the oddness of $\psi$ gives
\[
    f(z)=f(-z)=c\psi(-z)=-c\psi(z)=-f(z),
\]
and hence $f=0$. The final assertion follows because
$\operatorname{span}\{1,z^2,z^4,z^6\}$ is a finite-dimensional
subspace of the even axisymmetric function class, on which
$L_{q_*}$ is therefore injective.
\end{proof}

By \eqref{eq:Lq*W=} and Lemma \ref{lem:even-kernel}, we write
\[
    W=c_0+c_2z^2+c_4z^4+c_6z^6.
\]
The constant term is needed even though it does not appear on the
right-hand side, because $L_{q_*}z^2$ has a nonzero constant term.
Using
\[
    \Delta z^j=j(j-1)z^{j-2}-j(j+n-1)z^j
\]
and $L_{q_*}=\Delta+3(n+2)$, we obtain
\[
\begin{aligned}
    L_{q_*}z^2&=2+(n+4)z^2,\quad  L_{q_*}z^4&=12z^2-(n+6)z^4,\quad  L_{q_*}z^6&=30z^4-3(n+8)z^6.
\end{aligned}
\]
It follows that
\[
\begin{aligned}
    L_{q_*}W
    ={}&\bigl[3(n+2)c_0+2c_2\bigr]\\
    &+\bigl[(n+4)c_2+12c_4\bigr]z^2\\
    &+\bigl[-(n+6)c_4+30c_6\bigr]z^4
    -3(n+8)c_6z^6.
\end{aligned}
\]
Comparing coefficients therefore gives 
\[
\begin{aligned}
    c_0&=-\frac{6(2n-9)}{(n+3)(n+6)(n+8)},\qquad  & c_2=&\frac{9(n+2)(2n-9)}{(n+3)(n+6)(n+8)}, \\
    c_4&=\frac{6(4n+17)}{(n+6)(n+8)},\qquad  & c_6=&-\frac{n+11}{n+8}.    \\
\end{aligned}
\]
Hence,
\begin{equation}\label{eq:W-explicit}
\begin{split}
    W(z)={}&-\frac{6(2n-9)}{(n+3)(n+6)(n+8)}
      +\frac{9(n+2)(2n-9)}{(n+3)(n+6)(n+8)}z^2\\
      &+\frac{6(4n+17)}{(n+6)(n+8)}z^4
      -\frac{n+11}{n+8}z^6.
\end{split}
\end{equation}
The polynomial is orthogonal to $\psi$ by parity and hence is the unique solution of \eqref{eq:W} in the kernel complement.

\subsection{The third-order solvability condition}

Let $V$ denote the third-order support correction, so that
\[
    s_t=1+t\psi+t^2W+t^3V+O(t^4),
    \qquad
    q_t=q_*+b_{2,\mathrm{ax}}t^2+O(t^4).
\]
We now compute the coefficient of $t^3$.

Since
\[
    a_{s_t}
    =1+t a_\psi+t^2a_W+t^3a_V+O(t^4),
\]
the expansion
$\log(1+x)=x-\frac12x^2+\frac13x^3+O(x^4)$ gives
\[
    \log a_{s_t}\big|_{t^3}
    =a_V-a_\psi a_W+\frac13a_\psi^3.
\]
Similarly, the coefficient of $t^3$ in
$(n-1)\log b_{s_t}$ is
\[
    (n-1)\left(b_V-b_\psi b_W+\frac13b_\psi^3\right).
\]
On the other hand,
\[
    \log s_t
    =t\psi+t^2\left(W-\frac12\psi^2\right)
    +t^3\left(V-\psi W+\frac13\psi^3\right)+O(t^4).
\]
Because $q_t-q_*=b_{2,\mathrm{ax}}t^2+O(t^4)$, we have
\[
    (q_t-q_*)\log s_t
    =b_{2,\mathrm{ax}}t^3\psi+O(t^4),
\]
and hence
\[
    q_t\log s_t\big|_{t^3}
    =q_*\left(V-\psi W+\frac13\psi^3\right)
    +b_{2,\mathrm{ax}}\psi.
\]

Adding these contributions and using
\[
    a_V+(n-1)b_V+q_*V=L_{q_*}V,
\]
we obtain the third-order equation
\[
\begin{aligned}
    &L_{q_*}V+b_{2,\mathrm{ax}}\psi\\
    &\qquad=a_\psi a_W+(n-1)b_\psi b_W+q_*\psi W\\
    &\qquad\quad-\frac13\left(a_\psi^3+(n-1)b_\psi^3\right)
    -\frac{q_*}{3}\psi^3.
\end{aligned}
\]
Thus the third-order correction $V$ appears only through the term
$L_{q_*}V$.

We now multiply this equation by $\psi$ and integrate over $\Sph$.
Since $L_{q_*}$ is self-adjoint and $L_{q_*}\psi=0$,
\[
    \int_{\Sph}(L_{q_*}V)\psi\,d\sigma
    =\int_{\Sph}V(L_{q_*}\psi)\,d\sigma=0.
\]
Consequently, the unknown third-order correction $V$ is eliminated,
and we obtain
\begin{equation}\label{eq:b2-projection}
\begin{split}
    b_{2,\mathrm{ax}}\int_{\Sph}\psi^2\,d\sigma
     ={}&\int_{\Sph}
       \psi\bigl(a_\psi a_W+(n-1)b_\psi b_W\bigr)\,d\sigma
       +q_*\int_{\Sph}\psi^2W\,d\sigma\\
       &-\frac13\int_{\Sph}
       \psi\bigl(a_\psi^3+(n-1)b_\psi^3\bigr)\,d\sigma
       -\frac{q_*}{3}\int_{\Sph}\psi^4\,d\sigma.
\end{split}
\end{equation}
Therefore, $b_{2,\mathrm{ax}}$ is determined entirely by the
critical harmonic $\psi$ and the second-order correction $W$,
without solving for $V$. The terms involving $W$ are the
contribution of the second-order range equation \eqref{eq:W},
while $b_{2,\mathrm{ax}}\psi$ arises from the parameter variation
$(q_t-q_*)\log s_t$.

\begin{proof}[Proof of Theorem~\ref{thm:direction}]
To prove Theorem~\ref{thm:direction}, we need to compute $b_{2,\mathrm{ax}}$.

For functions of $z$, spherical integrals reduce to integrals on $[-1,1]$ with density proportional to
$(1-z^2)^{(n-2)/2}$. Integration by parts gives
\begin{equation}\label{eq:moments}
\begin{gathered}
    \frac1{|\Sph|}\int_{\Sph}z^{2j}\,d\sigma
    =\prod_{k=1}^{j}\frac{2k-1}{n+2k-1},
    \qquad
    \int_{\Sph}z^{2j+1}\,d\sigma=0,\\
    \frac1{|\Sph|}\int_{\Sph}\psi^2\,d\sigma
    =\frac{6n}{(n+1)(n+3)^2(n+5)}.
\end{gathered}
\end{equation}

To evaluate the mixed term, the contribution of $c z^j$ in \eqref{eq:W-explicit} to $(a_W,b_W)$ is
\[
    \bigl(c[j(j-1)z^{j-2}+(1-j^2)z^j],\
          c(1-j)z^j\bigr),
\]
with the $z^{j-2}$ term omitted for $j=0$. The pure radius term in \eqref{eq:b2-projection} uses
\[
    a_\psi^3+(n-1)b_\psi^3
    =216z^3-864z^5+1152z^7-8(n+63)z^9.
\]
Substituting these expressions and \eqref{eq:W-explicit} into \eqref{eq:b2-projection}, and applying \eqref{eq:moments} to the even powers up to degree twelve, yields
\begin{equation}\label{eq:b2}
    b_{2,\mathrm{ax}}
    =-\frac{36(n+2)(n+4)P(n)}
    {(n+3)^2(n+6)(n+7)(n+8)(n+9)(n+11)},
\end{equation}
where
\[
    P(n)=2n^5+4n^4-191n^3-658n^2-1221n-1296.
\]
Since $q=1/\alpha$, the exponent along the cubic branch is
$\alpha_{3,t}=1/q_t$. For sufficiently small $t$, $q_t$ remains
close to $q_*>0$, so we may expand the reciprocal in
\eqref{eq:expansion} as
\[
\begin{aligned}
    \alpha_{3,t}
    &=\frac{1}{q_*+b_{2,\mathrm{ax}}t^2+O(t^4)}=\frac1{q_*} \left(1+\frac{b_{2,\mathrm{ax}}}{q_*}t^2+O(t^4)\right)^{-1}\\
    &=\frac1{q_*}
      -\frac{b_{2,\mathrm{ax}}}{q_*^2}t^2+O(t^4).
\end{aligned}
\]
Because $\alpha_*=1/q_*$, this gives
\[
    \alpha_{3,t}
    =\alpha_*+A_{2,\mathrm{ax}}(n)t^2+O(t^4),
    \qquad
    A_{2,\mathrm{ax}}(n)
    =-\frac{b_{2,\mathrm{ax}}}{q_*^2}.
\]
In particular, the quadratic coefficients of $q_t$ and
$\alpha_{3,t}$ have opposite signs.

The coefficients of $P$ have one sign change, so Descartes' rule of signs gives precisely one positive root once existence is established. Since
\[
    P(10)=-30306,\qquad P(11)=32100,
\]
the root of $P$ lies in $(10,11)$. Thus $A_{2,\mathrm{ax}}(n)<0$ for $1\leq n\leq10$ and $A_{2,\mathrm{ax}}(n)>0$ for $n\geq11$. For positive sufficiently small $t$,
\[
    \frac{d}{dt}\alpha_{3,t}=2A_{2,\mathrm{ax}}(n)t+O(t^3)
\]
has the sign of $A_{2,\mathrm{ax}}(n)$. The image of the positive amplitude interval therefore contains the corresponding exponent interval in \eqref{eq:intervals}.
\end{proof}

\begin{rem}
    The critical axisymmetric kernel is one-dimensional in every dimension, and the transversality derivative in \eqref{eq:reduced} is always one. The change of direction occurs in the nonlinear projection \eqref{eq:b2-projection}. The multiplicity $n-1$ of the latitudinal radius enters both the mixed and pure cubic terms, and the spherical moments also depend on $n$. For example, in $\R^{12}$,
    \[
        \alpha_{3,t}=\frac{1}{28} +\frac{312975}{545968192}t^2+O(t^4).
    \]
\end{rem}

\begin{proof}[Proof of Corollary~\ref{cor:coexistence}]
For $n\geq11$, Theorem~\ref{thm:direction} gives
$A_{2,\mathrm{ax}}(n)>0$, and hence
\[
    \alpha_{3,t}
    =\alpha_*+\bigl(A_{2,\mathrm{ax}}(n)+o(1)\bigr)t^2.
\]
Thus $\alpha_{3,t}>\alpha_*$ for all sufficiently small $t>0$.
Moreover, $\alpha_{3,t}$ is continuous and strictly increasing on
a sufficiently small interval $(0,t_0)$. Its image therefore
contains $(\alpha_*,\alpha_*+\delta_n)$ for some $\delta_n>0$.
By Theorem~\ref{thm:branches}, every profile on this branch is a
closed, strictly convex, non-spherical axisymmetric shrinker.
This proves the corollary.
\end{proof}

\section{Construction by shooting from both poles}\label{sec:shooting}

In this section, we give an alternative and more explicit construction of the cubic axisymmetric branch.

Equation \eqref{eq:ode} has a singular endpoint at each pole.
We solve the regular problem separately from each pole and match the two solutions at the equator.

\begin{lem}\label{lem:north}
    For $a$ near $1$ and $q$ near $q_*$, there is a solution $U(z;a,q)$ of \eqref{eq:ode} on $[0,1]$ and slightly across the equator. It is analytic at the north pole, depends analytically on $(a,q)$ and satisfies
    \[
        U(1;a,q)=a,\qquad
        U_z(1;a,q)=a-a^{-q/n}.
    \]
\end{lem}

\begin{proof}
Put $x=1-z$ and $b=b_s$. Near $x=0$, equation \eqref{eq:ode} becomes
\[
    s_x=\frac{b-s}{1-x},\qquad
    xb_x=\frac{1-x}{2-x}(s^{-q}b^{1-n}-b),
    \qquad (s,b)|_{x=0}=(a,a^{-q/n}).
\]
The derivative of the right-hand side of the second equation with respect to $b$ at the pole is $-n/2$. With $S=s-a$ and $D=b-a^{-q/n}$, write that equation in the form
\[
    xD_x+\frac n2D=R(x,S,D),
    \qquad R(0,0,0)=R_D(0,0,0)=0.
\]
The inverse of $x\partial_x+n/2$ on analytic functions vanishing at $0$ is
\[
    f(x)\longmapsto\int_0^1 \tau^{n/2-1}f(\tau x)\,d\tau.
\]

Applying this inverse to the equation for $D$ and integrating the equation for $S$ from $0$, we obtain
\begin{align*}
    D(x)&=\int_0^1\tau^{n/2-1} R\bigl(\tau x,S(\tau x),D(\tau x)\bigr)\,d\tau,\\
    S(x)&=\int_0^x \frac{a^{-q/n}-a+D(u)-S(u)}{1-u}\,du.
\end{align*}
On a complex disk of radius $r<1$, the integrated equation for $S$ has Lipschitz constant $O(r)$.

The equation for $D$ has bounded dependence on $S$ and small Lipschitz constant in $D$ on a small ball.
In the norm $\max\{M\|S\|_\infty,\|D\|_\infty\}$, first choose $M$ large and then shrink the disk and the ball. The two integral equations give a contraction, uniformly for parameters near $(1,q_*)$. The analytic fixed point has the indicated pole data. 
Ordinary analytic dependence for \eqref{eq:ode} away from the pole extends it along the constant solution to the equator and slightly beyond.
\end{proof}

\begin{prop}\label{prop:shoot}
    For each sufficiently small nonzero signed half-difference $d$ of the two pole values, there is a locally unique matched solution with pole values $m(d)+d$ and $m(d)-d$, where $(m(d),q(d))$ extends to an even analytic function of $d$ at $0$ with $(m(0),q(0))=(1,q_*)$.
    These solutions form the cubic branch of Theorem~\ref{thm:direction}.
\end{prop}

\begin{proof}
Shoot from the north with $a=m+d$ and reflect the north-pole solution with $a=m-d$ to obtain the south-pole solution.
Matching at $z=0$ is equivalent to
\begin{equation}\label{eq:matching}
\begin{aligned}
    U(0;m+d,q)-U(0;m-d,q)&=0,\\
    U_z(0;m+d,q)+U_z(0;m-d,q)&=0.
\end{aligned}
\end{equation}
Let $w_q(z)=\partial_aU(z;1,q)$. This function is regular at $z=1$, with $w_q(1)=1$, and satisfies
\[
    (1-z^2)w_q''-nzw_q'+(n+q)w_q=0.
\]
At $q=q_*$, $w_{q_*}=\psi/\psi(1)$, so $w_{q_*}(0)=0$ and $w_{q_*}'(0)\ne0$. The second matching equation has derivative $2w_{q_*}'(0)$ in $m$ at the base point.
It determines $m=m(d,q)$, even in $d$, with $m(0,q)=1$.

After this substitution, divide the first equation in \eqref{eq:matching} by $2d$. The resulting analytic function equals $w_q(0)$ at $d=0$. The equation for \(w_q\) can be written in divergence form as
\[
    \bigl((1-z^2)^{n/2}w_q'\bigr)'+(n+q)(1-z^2)^{(n-2)/2}w_q=0.
\]
To compute its $q$ derivative, let $w=w_{q_*}$ and $\dot w=\partial_q w_q|_{q=q_*}$. The Lagrange identity gives
\[
    \left[(1-z^2)^{n/2}(w\dot w'-\dot w w')\right]_0^1
      =-\int_0^1 w^2(1-z^2)^{(n-2)/2}\,dz<0.
\]
The pole term vanishes by regularity. The equator term gives $\dot w(0)w'(0)$ on the left, so $\dot w(0)\ne0$.
The implicit function theorem now determines the even analytic function $q=q(d)$.

The two pieces agree in value and slope at an ordinary point of the ODE, hence join to a smooth solution there. 
Analyticity in $z$ at the poles gives smoothness on the sphere. Joint analyticity near the poles and smooth dependence on compact interior intervals imply that the matched profiles converge to $1$ in $C^{2,\beta}(S^n)$ as $d\to0$. Thus the support function and radius tensor remain positive. For $d\ne0$, the solution is nonconstant, and Theorem~\ref{thm:branches} identifies it with the degree-three branch. 
In terms of the harmonic amplitude $t$, the signed pole half-difference is $d=t\psi(1)+O(t^3)$ by
\eqref{eq:expansion} and the evenness of $W$.
\end{proof}

\end{document}